\documentclass[11pt,reqno]{amsart}
\usepackage{amssymb,mathtools,dsfont}
\usepackage[numbers,sort]{natbib}
\makeatletter\def\NAT@spacechar{~}\makeatother
\usepackage[hidelinks]{hyperref}
\usepackage{tikz}
\hypersetup{pdftitle={A fully polynomial-size relaxation scheme for knapsack polytopes},
  pdfkeywords={Knapsack polytope, extended formulations, extension complexity, optimality gap, dynamic programming}}

\newtheorem{theorem}{Theorem}
\newtheorem{proposition}{Proposition}
\newtheorem{lemma}{Lemma}
\theoremstyle{definition}

\newcommand{\R}{\mathbb{R}}
\newcommand{\Z}{\mathbb{Z}}
\newcommand{\F}{\mathbb{F}}
\newcommand{\one}{\mathbf{1}}
\newcommand{\set}[1]{\mathcal{#1}}
\newcommand{\defeq}{\coloneqq}
\newcommand{\bigO}[1]{\mathcal{O}(#1)}
\newcommand{\ind}[1]{\mathds{1}\{#1\}}
\newcommand{\E}{\mathbb{E}}
\newcommand{\bits}{\{0,1\}}
\newcommand{\pref}[2]{#1^{[#2]}}
\newcommand{\ceil}[1]{\left\lceil #1\right\rceil}
\newcommand{\Ggt}{G_{>}}
\newcommand{\Gle}{G_{\le}}
\DeclareMathOperator{\conv}{conv}
\DeclareMathOperator{\dist}{dist}

\DeclareMathOperator{\adj}{adj}

\title[An FPSRS for knapsack polytopes]
{A fully polynomial-size relaxation scheme for knapsack polytopes}

\author{Shaoning Han}
\thanks{ \noindent \hskip -5mm	
	S. Han: Department of Mathematics, and Institute of Operations Research and Analytics, National University of Singapore. Singapore 119076. \texttt{shaoninghan@nus.edu.sg}.
}

\author{Qing Zhou}
\thanks{ \noindent 	
	Q. Zhou: School of Business Administration, Northeastern University, Shenyang, China,  110167. \texttt{zhouqing@mail.neu.edu.cn}.
}

\begin{document}
\lefthyphenmin=2 \righthyphenmin=3
\begin{abstract}
The knapsack polytope is the convex hull of the feasible solutions of a 0--1 knapsack problem and plays a fundamental role in binary linear programming. It has remained an open question whether, for every $\epsilon>0$, the knapsack polytope can be approximated within a factor of $1+\epsilon$ by a polytope whose extension complexity is polynomial in the number of items and $1/\epsilon$. In this paper, we answer this question in the affirmative by constructing a fully polynomial-size relaxation scheme. Our construction relies on an extended formulation that approximately reproduces the dynamic program for the minimum knapsack problem simultaneously for all cost vectors. We show that the resulting relaxation approximates the maximum knapsack polytope within a factor of  (1+$\epsilon$) and that, after complementing the variables, it also approximates the minimum knapsack polytope within the same factor. 
\vspace{1em}

\noindent\textbf{Keywords}. Knapsack polytope, extended formulations, extension complexity, optimality gap, dynamic programming
\end{abstract}
\maketitle

\section{Introduction}\label{sec:intro}

In this paper, we consider the knapsack polytope
\begin{equation}\label{eq:P}
 P\defeq\conv\{x\in\bits^n:w^\top x\le b\},
\end{equation}
where $w\in\R_+^n$ is the vector of weights of $n$ items and $b\ge0$ is the capacity of the knapsack. Observe that every linear inequality in binary variables can be turned into a knapsack constraint by complementing the variables with negative coefficients. Consequently, every valid inequality for $P$ is also valid for any 0--1 program with such a constraint and can be used to strengthen its linear programming relaxation. For this reason, the knapsack polytope plays a central role in the study of 0--1 programming.

Since the knapsack problem is NP-hard, a complete linear description of $P$ is out of reach in general. Therefore, research has focused on strong valid inequalities and facets of $P$, such as the cover inequalities, starting with the seminal work of \citet{Balas75}, \citet{Wolsey75} and \citet{HJP75}. For a comprehensive survey, we refer the reader to \citet{Hojny20}. The strength of the resulting relaxations can be measured by how well they approximate $P$. Given $\epsilon>0$, we say that a polytope $Q$ \emph{approximates $P$ within a factor of $1+\epsilon$} if
\begin{equation}\label{eq:approx-P}
 P\subseteq Q\subseteq(1+\epsilon)P.
\end{equation}
In other words, $Q$ yields a linear programming relaxation of the knapsack problem whose optimality gap is at most $1+\epsilon$ for every cost vector. Relaxations of this kind are called approximate formulations~\cite{Bienstock08} or $\epsilon$-approximated formulations~\cite{FS15} in the literature. Unfortunately, as shown by \citet{FS15}, no formulation in the original space of variables can approximate $P$ within a factor of $1+\epsilon$ with polynomially many inequalities, even for a fixed $\epsilon$.

Polytopes can often be described compactly in a lifted space by introducing additional auxiliary variables. Recall that an \emph{extended formulation} of a polytope $Q\subseteq\R^n$ is a linear system in variables $(x,\lambda)$ such that projecting out the additional variables $\lambda$ yields $Q$. The \emph{extension complexity} of $Q$ is the minimum number of inequalities in an extended formulation of $Q$. However, due to the NP-hardness of the knapsack problem, $P$ is not expected to admit an extended formulation of polynomial size. Moreover, there exist knapsack polytopes whose extension complexity is $2^{\Omega(\sqrt n)}$~\cite{PV13,AT15}. \citet{GJW18} further improve this lower bound to $2^{\Omega(n/\log n)}$.

A natural question is how the extension complexity of approximate polytopes grows with $1/\epsilon$. For the knapsack problem itself, the classical result~\cite{IK75} shows that the problem admits a fully polynomial-time approximation scheme, which can compute a solution within a factor of $1+\epsilon$ of the optimum in time polynomial in $n$ and $1/\epsilon$ by exploiting the given cost vector. In contrast, an approximation of $P$ must serve all cost vectors at the same time. Following \citet{FS15}, we say that the knapsack polytope admits a \emph{fully polynomial-size relaxation scheme} if, for every $\epsilon>0$, there exists a polytope $Q$ satisfying \eqref{eq:approx-P} whose extension complexity is polynomial in $n$ and $1/\epsilon$. To the best of our knowledge, the best complexity bound is achieved by \citet{Bienstock08}, who, motivated by \citet{VW06}, constructs a polytope $Q$ satisfying \eqref{eq:approx-P} whose extension complexity is $n^{\mathcal O(1/\epsilon)}$ using disjunctive programming. Whether such a scheme exists has been posed as an open question by \citet{PV13} and \citet{FS15}. It also appears as \href{https://optimization-online.org/wp-content/uploads/2019/04/7162.pdf\#page=35}{Question~14} in the survey of \citet{Hojny20}.

The same question arises for the minimum knapsack problem. Complementing all variables maps $P$ onto the \emph{minimum knapsack polytope}
\[
 \bar P\defeq\one-P=\conv\{y\in\bits^n:w^\top y\ge d\},
\]
where $d\defeq w^\top\one-b$ is the demand to be covered. Given $\epsilon>0$, we say that a polytope $\bar Q$ \emph{approximates $\bar P$ within a factor of $1+\epsilon$} if
\begin{equation}\label{eq:approx-Pbar}
 \bar P\subseteq\bar Q\subseteq\frac{\bar P+\epsilon[0,1]^n}{1+\epsilon}.
\end{equation}
As we show in Section~\ref{sec:prelim}, for $\bar Q\subseteq[0,1]^n$, this is equivalent to an optimality gap of at most $1+\epsilon$ for the minimum knapsack problem with any nonnegative cost vector.

For this problem, \citet{BM12} obtain a relaxation of polynomial size for fixed $\epsilon$ whose optimality gap is at most $1+\epsilon$ using disjunctive programming. However, their disjunctions depend on the order of the items by cost. For a fixed number of knapsack constraints, \citet{Pritchard10} constructs a relaxation that is independent of the profits in the packing case but not of the costs in the covering case. The author also observes that, even for a single covering constraint, no approximation of $\bar P$ within a constant factor by a polytope of polynomial extension complexity was known. A classical way to strengthen covering relaxations is to add the knapsack cover inequalities of \citet{CFLP00}, which yield an approximation of $\bar P$ within a factor of two. As there can be exponentially many such inequalities, \citet{BFHS18} enforce them approximately in an extended space and obtain an approximation of $\bar P$ within a factor of $2+\epsilon$ whose extension complexity is $(1/\epsilon)^{\mathcal O(1)}n^{\mathcal O(\log n)}$.

\subsection{Contributions and outline}
In this paper, we show that the knapsack polytope admits a fully polynomial-size relaxation scheme. More precisely, for every $\epsilon>0$, we construct a polytope $Q$ that approximates $P$ within a factor of $1+\epsilon$ and whose extension complexity is polynomial in $n$ and $1/\epsilon$. Moreover, the polytope $\one-Q$ approximates $\bar P$ within the same factor. Hence, a single formulation yields relaxations with optimality gap at most $1+\epsilon$ for the knapsack and the minimum knapsack problem, regardless of the profits and costs. For rational data, the formulation can be constructed in time polynomial in the input size and $1/\epsilon$.

The remainder of the paper is organized as follows. In Section~\ref{sec:prelim}, we relate the two notions of approximation to optimality gaps, introduce the lifting of discrete models and recall the dynamic program for the minimum knapsack problem. In Section~\ref{sec:main}, we state the main result and reduce it to the approximation of the distributions of partial sums. We present the extended formulation in Section~\ref{sec:formulation} and analyze it in Section~\ref{sec:analysis}. In Section~\ref{sec:maps}, we construct the linear maps used in the formulation. Finally, we conclude the paper in Section~\ref{sec:conclusion}. The construction of the formulation for rational data is given in Appendix~\ref{app:rational}.

\subsection{Notation}
For a positive integer $n$, we let $[n]\defeq\{1,\dots,n\}$ and $[0]\defeq\emptyset$. For $a\in\R^n$ and $S\subseteq[n]$, we write $a(S)\defeq\sum_{i\in S}a_i$. We denote by $\one$ the all-ones vector and by $e_i$ the $i$th unit vector, whose dimensions will be clear from the context. Sums and scalar multiples of sets are understood in the Minkowski sense. For example, $\one-P=\{\one-x:x\in P\}$ and $(1+\epsilon)P=\{(1+\epsilon)x:x\in P\}$. We write $\ind{A}$ for the indicator of an event $A$. The \emph{size} of a linear system is the total number of its variables and constraints. In particular, the size of an extended formulation of a polytope is an upper bound on its extension complexity.

\section{Preliminaries}\label{sec:prelim}

In this section, we first express the two notions of approximation in terms of optimal values. We then describe how a model with discrete variables is lifted to a linear system, which is the basis of our formulation. Finally, we recall the dynamic program for the minimum knapsack problem and discuss the obstacle to turning it into a formulation of polynomial size.

\subsection{Approximations of knapsack polytopes}\label{sec:approx}

For $c\in\R_+^n$, we consider the knapsack problem and the minimum knapsack problem
\begin{align}
 v(c)&\defeq\max\{c^\top x:x\in\bits^n,\ w^\top x\le b\},\label{eq:kp}\tag{KP}\\
 z(c)&\defeq\min\{c^\top y:y\in\bits^n,\ w^\top y\ge d\}.\label{eq:mkp}\tag{MKP}
\end{align}
Their optimal values are the maximum of $c^\top x$ over $P$ and the minimum of $c^\top y$ over $\bar P$, respectively. Since $y=\one-x$ maps the feasible solutions of \eqref{eq:kp} onto those of \eqref{eq:mkp}, we have $v(c)+z(c)=c^\top\one$. Moreover, since the weights are nonnegative, $P$ is down-monotone, that is, $x\in P$ and $0\le x'\le x$ imply $x'\in P$. As a consequence, the inclusions in \eqref{eq:approx-P} and \eqref{eq:approx-Pbar} can be verified with nonnegative vectors $c$ only. The following proposition makes this precise.

\begin{proposition}\label{prop:equivalence}
Let $Q\subseteq[0,1]^n$ be a polytope and let $\epsilon>0$.
\begin{enumerate}
 \item[\textup{(a)}] $Q\subseteq(1+\epsilon)P$ if and only if $\max_{x\in Q}c^\top x\le(1+\epsilon)v(c)$ for all $c\in\R_+^n$.
 \item[\textup{(b)}] $Q\subseteq(P+\epsilon[0,1]^n)/(1+\epsilon)$ if and only if $z(c)\le(1+\epsilon)\min_{y\in\one-Q}c^\top y$ for all $c\in\R_+^n$.
\end{enumerate}
\end{proposition}
\begin{proof}
Let $K\subseteq\R_+^n$ be a down-monotone polytope. If a linear inequality is valid for $K$, then so is the inequality obtained by replacing its negative coefficients with zero. Therefore, $K$ is the set of nonnegative solutions of a system of linear inequalities with nonnegative coefficients. It follows that a polytope $Q\subseteq\R_+^n$ is contained in $K$ if and only if
\begin{equation}\label{eq:support}
 \max_{x\in Q}c^\top x\le\max_{x\in K}c^\top x\qquad\forall c\in\R_+^n.
\end{equation}
We apply \eqref{eq:support} to the down-monotone polytopes $K=(1+\epsilon)P$ and $K=(P+\epsilon[0,1]^n)/(1+\epsilon)$. For $c\in\R_+^n$, the right-hand side of \eqref{eq:support} equals $(1+\epsilon)v(c)$ in the first case, which proves Part~(a). In the second case, it equals
\[
 \frac{v(c)+\epsilon c^\top\one}{1+\epsilon}=c^\top\one-\frac{z(c)}{1+\epsilon}.
\]
Since $\max_{x\in Q}c^\top x=c^\top\one-\min_{y\in\one-Q}c^\top y$, condition \eqref{eq:support} in the second case is equivalent to the inequalities in Part~(b).
\end{proof}

\subsection{Lifting a discrete model}\label{sec:lifting}

We obtain our formulation by lifting a model with discrete variables to a linear system whose variables describe the joint distributions of small groups of these variables. The construction is closely related to the reformulation-linearization technique of \citet{SA90}.

Consider finitely many discrete variables $\xi_i$, $i\in I$, where each $\xi_i$ takes values in a finite set $\set D_i$. For $J\subseteq I$, we write $\xi_J\defeq(\xi_i)_{i\in J}$. A constraint on $\xi_J$ is a subset of $\prod_{i\in J}\set D_i$. The variables together with a finite set of such constraints form a \emph{discrete model}. For $J\subseteq I$, we denote by $\Omega_J$ the set of assignments of values to $\xi_J$ that satisfy all constraints involving only variables in $J$. For $\zeta\in\Omega_J$ and $J'\subseteq J$, we write $\zeta_{J'}$ for the restriction of $\zeta$ to $J'$.

Given a positive integer $k$, let $\set I_k\defeq\{J\subseteq I:|J|\le k\}$. The \emph{level-$k$ lifting} of the model is the linear system
\begin{subequations}\label{eq:lifting}
\begin{align}
 &\sum_{\zeta\in\Omega_J}\lambda_J(\zeta)=1 &&\forall J\in\set I_k,\label{eq:normal}\\
 &\sum_{\zeta\in\Omega_J:\,\zeta_{J'}=\zeta'}\lambda_J(\zeta)=\lambda_{J'}(\zeta')
 &&\forall J'\subseteq J\in\set I_k,\ \zeta'\in\Omega_{J'},\label{eq:marginal}\\
 &\lambda_J(\zeta)\ge0 &&\forall J\in\set I_k,\ \zeta\in\Omega_J.\label{eq:nonnegative}
\end{align}
\end{subequations}
A solution of \eqref{eq:lifting} assigns to each set of at most $k$ variables a probability distribution on its allowed assignments such that the distributions of nested sets are consistent. Every assignment of values to all variables that satisfies all constraints yields a solution of \eqref{eq:lifting} by setting $\lambda_J(\zeta)=\ind{\xi_J=\zeta}$. However, the distributions given by a solution of \eqref{eq:lifting} need not be the marginals of a single distribution of all variables. This limitation is the main source of difficulty in our analysis.

Let $\lambda$ be a solution of \eqref{eq:lifting}. For an event $C$ involving at most $k$ variables, we denote by $\mu[C]$ the probability of $C$ under the distribution $\lambda_J$ of any set $J\in\set I_k$ containing these variables, which does not depend on the choice of $J$ by \eqref{eq:marginal}. Similarly, we let $\mu[\varphi]\defeq\sum_{\zeta\in\Omega_J}\lambda_J(\zeta)\varphi(\zeta)$ for a function $\varphi$ of $\xi_J$ with $J\in\set I_k$ and extend $\mu$ linearly to sums of such functions. Finally, the lifting is compatible with conditioning. Indeed, if $\mu[\xi_i=\beta]>0$ for some $i\in I$ and $\beta\in\set D_i$, then the conditional distributions of $\xi_J$ given $\xi_i=\beta$, computed from $\lambda_{J\cup\{i\}}$ for $J\in\set I_{k-1}$, form a solution of the level-$(k-1)$ lifting.

\subsection{Integral weights and dynamic programming}\label{sec:dp}

Both the dynamic program for \eqref{eq:mkp} and the binary representations used in our formulation require integral weights. We assume $d>0$ throughout, since $P=\bar P=[0,1]^n$ if $d\le0$. We replace $w$ and $d$ by nonnegative integral weights $a_1,\dots,a_n$ and a positive integral demand $D$ such that
\begin{equation}\label{eq:weights}
 \{y\in\bits^n:w^\top y\ge d\}=\{y\in\bits^n:a^\top y\ge D\}.
\end{equation}
We also require that $a^\top\one<2^m$ for a positive integer $m$, which bounds the number of bits of all partial sums. The following lemma shows that $m$ can be chosen polynomial in $n$.

\begin{lemma}\label{lem:compression}
There exist $a\in\Z_+^n$ and a positive integer $D$ satisfying \eqref{eq:weights} and $a^\top\one<2^m$ with $m=\bigO{n\log(2n)}$.
\end{lemma}
\begin{proof}
Consider the linear system
\[
 \begin{aligned}
 a(S)&\ge D &&\forall S\subseteq[n]\text{ with }w(S)\ge d,\\
 a(S)&\le D-1 &&\forall S\subseteq[n]\text{ with }w(S)<d,\\
 a&\ge0,\quad D\ge 1
 \end{aligned}
\]
in the variables $(a,D)\in\R^{n+1}$. Since $d>0$, every sufficiently large multiple of $(w,d)$ satisfies this system. Its feasible region is contained in the nonnegative orthant and thus has an extreme point. All coefficients and right-hand sides of the system belong to $\{-1,0,1\}$. By Cramer's rule, multiplying the extreme point by the absolute value of the determinant of a basis matrix yields an integral vector. This vector is still feasible. By Hadamard's inequality, its entries are at most $(n+1)^{(n+1)/2}$. Hence, it satisfies \eqref{eq:weights} and $a^\top\one<2^m$ with $m=\bigO{n\log(2n)}$.
\end{proof}

From now on, we assume that $a$ and $D$ satisfy \eqref{eq:weights} and $a^\top\one<2^m$. For $c\in\R_+^n$, $j=0,\dots,n$ and an integer $t\ge0$, let
\[
 f_j(t)\defeq\min\{c(S):S\subseteq[j],\ a(S)\ge t\}
\]
be the minimum cost of covering a demand of $t$ with the first $j$ items, where the minimum over the empty set is $+\infty$. These are the value functions of the dynamic program for \eqref{eq:mkp}. In particular, $f_n(D)=z(c)$. For a feasible solution $y$ of \eqref{eq:mkp}, we call $W_j\defeq\sum_{i=1}^ja_iy_i$, $j=0,\dots,n$, its \emph{partial sums}. They satisfy
\begin{equation}\label{eq:recursion}
 \begin{aligned}
 &f_0(W_0)=0,\\
 &f_j(W_j)\le f_{j-1}(W_{j-1})+c_jy_j\qquad\forall j\in[n],\\
 &f_n(W_n)\ge z(c).
 \end{aligned}
\end{equation}
Indeed, an optimal set for $f_{j-1}(W_{j-1})$, together with item $j$ if $y_j=1$, covers a demand of $W_j$. Summing the inequalities in \eqref{eq:recursion} recovers $c^\top y\ge z(c)$.

This argument extends to fractional points. Any $y\in\bar P$ can be written as $y=\E[Y]$ for a random feasible solution $Y$ of \eqref{eq:mkp}. Since the partial sums $W_j$ of $Y$ satisfy \eqref{eq:recursion} for every realization, $y$ satisfies \eqref{eq:recursion} with each $f_j(W_j)$ replaced by $\E[f_j(W_j)]$.

If $D$ is bounded by a polynomial in $n$, the dynamic program yields a formulation of $\bar P$ of polynomial size. Since partial sums beyond $D$ do not matter for covering the demand, we can truncate them at $D$. The general construction of \citet{MRC90} then turns the dynamic program into a network flow formulation of $\bar P$ of size $\bigO{nD}$. However, the partial sums can take exponentially many values in general. This is the main obstacle that our formulation has to overcome.

\section{Main result}\label{sec:main}

In this section, we state the main result of the paper and reduce it to the construction of a linear system that approximates the distributions of the partial sums.

\begin{theorem}\label{thm:main}
For any $w\in\R_+^n$, $b\ge 0$ and $\epsilon>0$, there exists a polytope $Q\subseteq\{x\in[0,1]^n:w^\top x\le b\}$ with extension complexity polynomial in $n$ and $1/\epsilon$ such that
\begin{equation}\label{eq:inclusion}
 P\subseteq Q\subseteq (1+\epsilon)P\ \cap\
 \frac{P+\epsilon[0,1]^n}{1+\epsilon}.
\end{equation}
For rational data, an extended formulation of $Q$ of size polynomial in $n$ and $1/\epsilon$ can be constructed in time polynomial in the input size and $1/\epsilon$.
\end{theorem}

In particular, $Q$ approximates $P$ and $\one-Q$ approximates $\bar P$ within a factor of $1+\epsilon$.

\subsection{Reduction to bounded integral costs}\label{sec:bounded}

We first show that Theorem~\ref{thm:main} follows from an additive guarantee for integral costs bounded by a polynomial in $n$ and $1/\epsilon$. This guarantee is the following result, which we prove in Section~\ref{sec:distributions}.

\begin{theorem}\label{thm:additive}
For any positive integer $H$, there exists a polytope $R$ with extension complexity polynomial in $n$ and $H$ such that
\begin{align}
 &\bar P\subseteq R\subseteq\{y\in[0,1]^n:w^\top y\ge d\},\label{eq:R}\\
 &\min_{y\in R}p^\top y\ge z(p)-1\qquad\forall p\in\{0,\ldots,H\}^n.\label{eq:unit}
\end{align}
\end{theorem}

\begin{proof}[Proof of Theorem~\ref{thm:main}]
Let $H\defeq\ceil{(n+1)(1+1/\epsilon)}$, let $R$ be as in Theorem~\ref{thm:additive} and define
\[
 Q\defeq\{x\in\one-R:x_i=0\text{ for all }i\in[n]\text{ with }w_i>b\}.
\]
Every feasible solution $x$ of \eqref{eq:kp} satisfies $\one-x\in\bar P\subseteq R$ and $x_i=0$ whenever $w_i>b$. Hence, $P\subseteq Q$. Moreover, $Q\subseteq[0,1]^n$ and $w^\top x\le b$ for all $x\in Q$ by \eqref{eq:R}.

It suffices to show that
\begin{equation}\label{eq:twobounds}
 c^\top x-v(c)\le\frac{\epsilon}{1+\epsilon}\min\{v(c),z(c)\}\qquad\forall x\in Q,\ c\in\R_+^n.
\end{equation}
Since $v(c)=c^\top\one-z(c)$ and $c^\top x=c^\top\one-c^\top(\one-x)$, \eqref{eq:twobounds} implies both conditions of Proposition~\ref{prop:equivalence}, which proves \eqref{eq:inclusion}.

To prove \eqref{eq:twobounds}, fix $x\in Q$ and $c\in\R_+^n$, let $\nu\defeq\min\{v(c),z(c)\}$ and define $\hat c\in\R_+^n$ by $\hat c_i\defeq\min\{c_i,\nu\}$. We first show that
\begin{equation}\label{eq:truncation}
 c^\top x-v(c)\le\hat c^\top x-v(\hat c).
\end{equation}
If $\nu=v(c)$, then every item with $c_i>\nu$ satisfies $w_i>b$. Hence, these items belong to no feasible solution of \eqref{eq:kp} and satisfy $x_i=0$, which implies equality in \eqref{eq:truncation}. If $\nu=z(c)$, then $z(\hat c)=z(c)$. Indeed, a feasible solution of \eqref{eq:mkp} that contains an item with $c_i>\nu$ has cost at least $\nu$ with respect to $\hat c$, while the cost of any other solution is unchanged. Since $\hat c\le c$ and $\one-x\ge0$, one has
\[
 c^\top x-v(c)=z(c)-c^\top(\one-x)
 \le z(\hat c)-\hat c^\top(\one-x)=\hat c^\top x-v(\hat c).
\]

Next, since $0\le\hat c\le \nu\one$, there exists $p\in\{0,\ldots,H\}^n$ with
\[
 \frac{\nu}{H}p\le\hat c\le\frac{\nu}{H}(p+\one).
\]
Since $\one-x\in R$, \eqref{eq:unit} yields $p^\top x-v(p)=z(p)-p^\top(\one-x)\le1$. Together with $\one^\top x\le n$ and $v(\hat c)\ge(\nu/H)v(p)$, we obtain
\[
 \hat c^\top x-v(\hat c)
 \le\frac{\nu}{H}\big(p^\top x+n-v(p)\big)
 \le\frac{n+1}{H}\,\nu\le\frac{\epsilon}{1+\epsilon}\,\nu.
\]
Combined with \eqref{eq:truncation}, this proves \eqref{eq:twobounds}.

Finally, we obtain an extended formulation of $Q$ from one of $R$ by substituting $y=\one-x$ and adding the equations $x_i=0$ for $w_i>b$. By the choice of $H$, the extension complexity of $Q$ is polynomial in $n$ and $1/\epsilon$. We prove the last statement of Theorem~\ref{thm:main} in Appendix~\ref{app:rational}.
\end{proof}

Theorem~\ref{thm:additive} is closely related to the study of valid inequalities with bounded coefficients for the minimum knapsack polytope. For a fixed positive integer $h$, \citet[Theorem~6]{BFF22} separate the valid inequalities $p^\top y\ge\alpha$ with $p_i,\alpha\in\{0,\ldots,h\}$ up to an arbitrarily small additive error in polynomial time. Given $\tau>0$, applying \eqref{eq:unit} to the vectors $\ceil{1/\tau}p$ with $H=\ceil{1/\tau}h$ shows that a single relaxation with extension complexity polynomial in $n$, $h$ and $1/\tau$ satisfies all these inequalities up to an additive error of $\tau$.

\subsection{Approximating the distributions of partial sums}\label{sec:distributions}

To prove Theorem~\ref{thm:additive}, we fix $p\in\{0,\ldots,H\}^n$, let $N\defeq nH$ and consider the value functions $f_j$ of Section~\ref{sec:dp} for the cost vector $p$.

Each $f_j$ is a step function with at most $N$ breakpoints. To see this, let
\[
 T_j(\kappa)\defeq\max\{a(S):S\subseteq[j],\ p(S)\le\kappa\},\quad j=0,\dots,n,\ \kappa=0,\dots,N-1,
\]
be the maximum weight that the first $j$ items can provide within a budget of $\kappa$. For $0\le t\le a([j])$, we have $f_j(t)>\kappa$ if and only if $t>T_j(\kappa)$. Since $f_j(t)$ is an integer between $0$ and $N$, it follows that
\begin{equation}\label{eq:step}
 f_j(t)=\sum_{\kappa=0}^{N-1}\ind{t>T_j(\kappa)}.
\end{equation}
Let $y\in\bar P$ and let $Y$ be a random feasible solution of \eqref{eq:mkp} with $\E[Y]=y$, as in Section~\ref{sec:dp}. By \eqref{eq:step}, we have
\begin{equation}\label{eq:expectation}
 \E[f_j(W_j)]=\sum_{\kappa=0}^{N-1}\Pr(W_j>T_j(\kappa)).
\end{equation}
The breakpoints $T_j(\kappa)$ depend on $p$, but the distributions of the partial sums do not. Since $T_j(0)$ can be any subset sum of $a_1,\dots,a_j$, a single formulation for all cost vectors must approximate $\Pr(W_j>t)$ for all thresholds $t$.

The probabilities of consecutive partial sums are related as follows. For $\beta\in\bits$ and thresholds $t,t'$ with $t\ge t'+\beta a_j$, we have
\begin{equation}\label{eq:probtransition}
 \Pr(W_j>t,\ Y_j=\beta)\le\Pr(W_{j-1}>t',\ Y_j=\beta).
\end{equation}

We now formulate conditions under which a linear system reproduces \eqref{eq:recursion} in expectation. Let $\set T\defeq\{0,\dots,2^m-1\}$ be the set of thresholds. Consider a linear system in variables $(y,\lambda)$ together with linear functions $A_j(t)$ and $A_{ji}^\beta(t)$ of $\lambda$ for $j=0,\dots,n$, $i\in[n]$, $\beta\in\bits$ and $t\in\set T$. These functions approximate $\Pr(W_j>t)$ and $\Pr(W_j>t,\ Y_i=\beta)$, respectively. Let $\pi_{i1}\defeq y_i$ and $\pi_{i0}\defeq1-y_i$ for $i\in[n]$. Given $0<\delta\le1$, we require that every feasible point of the system satisfies
\begin{align}
 &A_j(t)=A_{ji}^0(t)+A_{ji}^1(t)\quad\text{and}\quad
 0\le A_{ji}^\beta(t)\le (1+\delta)\pi_{i\beta},\label{eq:split}\\
 &A_0(t)=0\quad\text{and}\quad A_n(t)\ge 1-\delta\ \text{ if }t<D,\label{eq:endpoints}\\
 &A_{jj}^\beta(t)\le A_{j-1,j}^\beta(t')+\delta \pi_{j\beta}
 \ \text{ if }j\in[n],\ t'\in\set T\text{ and }t\ge t'+\beta a_j.\label{eq:transition}
\end{align}
Conditions \eqref{eq:split} and \eqref{eq:endpoints} reflect elementary properties of these probabilities and the facts that $W_0=0$ and $W_n\ge D$, whereas condition \eqref{eq:transition} is the counterpart of \eqref{eq:probtransition}. The following proposition, which we prove in Sections~\ref{sec:formulation}--\ref{sec:maps}, provides such a system.

\begin{proposition}\label{prop:comparison}
For any $0<\delta\le 1$, there exist a linear system in variables $(y,\lambda)$ and linear functions $A_j(t)$ and $A_{ji}^\beta(t)$ of $\lambda$ such that the system has size polynomial in $n$, $m$ and $1/\delta$, every feasible point satisfies \eqref{eq:split}--\eqref{eq:transition} and projecting out $\lambda$ yields a polytope $R$ that satisfies \eqref{eq:R}.
\end{proposition}

\begin{proof}[Proof of Theorem~\ref{thm:additive}]
Let $\delta\defeq1/((n+2)N)$, let the system and $R$ be as in Proposition~\ref{prop:comparison} and fix a feasible point $(y,\lambda)$. In view of \eqref{eq:expectation}, we let
\[
 \Phi_j\defeq\sum_{\kappa=0}^{N-1}A_j(T_j(\kappa)),\qquad j=0,\dots,n.
\]
We first show that
\begin{equation}\label{eq:Phirecursion}
 \Phi_j\le \Phi_{j-1}+(1+\delta)p_jy_j+N\delta\qquad\forall j\in[n].
\end{equation}
Fix $j\in[n]$ and $\beta\in\bits$. For $\kappa\ge\beta p_j$, \eqref{eq:transition} applies to $t=T_j(\kappa)$ and $t'=T_{j-1}(\kappa-\beta p_j)$, because $T_j(\kappa)\ge T_{j-1}(\kappa-\beta p_j)+\beta a_j$ by the definition of $T_j$. For the remaining $\beta p_j$ values of $\kappa$, we use the upper bound in \eqref{eq:split}. Together with the nonnegativity in \eqref{eq:split}, this yields
\[
 \begin{aligned}
 \sum_{\kappa=0}^{N-1}A_{jj}^\beta(T_j(\kappa))
 &\le (1+\delta)\beta p_j \pi_{j\beta}+
 \sum_{\kappa=\beta p_j}^{N-1}\left(A_{j-1,j}^\beta(T_{j-1}(\kappa-\beta p_j))
                    +\delta \pi_{j\beta}\right)\\
 &\le (1+\delta)\beta p_j \pi_{j\beta}+
 \sum_{\kappa=0}^{N-1}A_{j-1,j}^\beta(T_{j-1}(\kappa))+N\delta \pi_{j\beta}.
 \end{aligned}
\]
Summing over $\beta\in\bits$ and using the equation in \eqref{eq:split}, we obtain \eqref{eq:Phirecursion}.

Since $T_n(\kappa)<D$ for $\kappa<z(p)$, condition \eqref{eq:endpoints} and the nonnegativity in \eqref{eq:split} give $\Phi_n\ge(1-\delta)z(p)$. Moreover, $\Phi_0=0$ by \eqref{eq:endpoints}. Summing \eqref{eq:Phirecursion} over $j$ and using $z(p)\le N$ and $p^\top y\le N$, we obtain
\[
 z(p)-N\delta\le (1-\delta)z(p)\le \Phi_n
 \le (1+\delta)p^\top y+nN\delta
 \le p^\top y+(n+1)N\delta.
\]
Hence, $p^\top y\ge z(p)-(n+2)N\delta=z(p)-1$, which proves \eqref{eq:unit}. Finally, $R$ satisfies \eqref{eq:R} by Proposition~\ref{prop:comparison}. Its extension complexity is polynomial in $n$ and $H$, since $m=\bigO{n\log(2n)}$ and $1/\delta=(n+2)nH$.
\end{proof}

\section{The extended formulation}\label{sec:formulation}

In this section, we construct the linear system of Proposition~\ref{prop:comparison} as the lifting of a discrete model that represents the partial sums $W_j$ in binary. Since a solution of the lifting only provides the joint distributions of a few variables, the main task is to express the comparison of a partial sum with a threshold through events that involve a few variables each.

\subsection{Comparison with a threshold}\label{sec:prefix}

We represent an integer $W\in\set T$ by its $m$ bits $W[1],\dots,W[m]$, ordered from the most significant to the least significant one. For $\ell=0,\dots,m$, the \emph{prefix} of $W$ of length $\ell$ is the vector
\[
 \pref W\ell\defeq(W[1],\dots,W[\ell],0,\dots,0)\in\bits^m.
\]
Given a threshold $t\in\set T$, we have
\begin{equation}\label{eq:first}
 \ind{W>t}=\sum_{\ell=1}^m
 \ind{\pref W{\ell-1}=\pref t{\ell-1}}\ind{W[\ell]>t[\ell]}.
\end{equation}
Apart from the prefix $\pref W{\ell-1}$, each term in \eqref{eq:first} involves a single bit of $W$. In contrast, a discrete variable representing the prefix would have $2^{\ell-1}$ values. Instead, we compare $\pref W{\ell-1}$ and $\pref t{\ell-1}$ through their images under linear maps that take polynomially many values.

A classical choice of linear maps over a finite field $\F_q$ is $u\mapsto\sum_{i=1}^mu[i]\sigma^{i-1}$, $\sigma\in\F_q$. For distinct vectors $U,u\in\bits^m$, the images of $U$ and $u$ coincide for at most $m-1$ values of $\sigma$. However, the event $U\ne u$ involves $m$ variables, whereas a solution of \eqref{eq:lifting} only provides joint distributions of at most $k$ variables. Therefore, we fix a bit $i$ and bound the probability that the images coincide while $U[i]\ne u[i]$. This requires additional variables and constraints that link the image of $U$ to its bits.

Specifically, given a finite field $\F_q$, a positive integer $L$ and linear maps $h_\sigma:\F_q^m\to\F_q^{L+1}$ indexed by a finite set $\Sigma$, we consider discrete models whose variables include the bits $U[1],\dots,U[m]$ of a vector $U\in\bits^m$ and, for each $\sigma\in\Sigma$, an image variable $H_\sigma$ with values in $\F_q^{L+1}$ that represents $h_\sigma(U)$. We denote by $\E_\sigma$ the average over $\sigma\in\Sigma$ and use the same notation for averages over other finite sets. The following lemma, which we prove in Section~\ref{sec:maps}, provides such maps and models.

\begin{lemma}\label{lem:test}
For any positive integer $m$ and $0<\eta\le1$, there exist a finite field $\F_q$, a positive integer $L$, linear maps $h_\sigma:\F_q^m\to\F_q^{L+1}$ indexed by a finite set $\Sigma$ and a discrete model as above with the following properties.
\begin{enumerate}
 \item[\textup{(a)}] For every $U\in\bits^m$, the assignment of $U$ to the bits and of $h_\sigma(U)$ to $H_\sigma$, $\sigma\in\Sigma$, extends to an assignment of all variables that satisfies all constraints.
 \item[\textup{(b)}] For every solution of the level-$k$ lifting with $k\ge 8$ of the model, every $u\in\bits^m$ and every $i\in[m]$,
 \begin{equation}\label{eq:collision}
 \E_\sigma\mu[H_\sigma=h_\sigma(u),\ U[i]\ne u[i]]
 \le \eta\,\mu[U[i]\ne u[i]].
 \end{equation}
 \item[\textup{(c)}] Each constraint involves two variables. Moreover, $|\Sigma|$, $q^{L+1}$, the number of variables, the sizes of their domains and the number of constraints are polynomial in $m$ and $1/\eta$.
\end{enumerate}
\end{lemma}

\subsection{The discrete model and its lifting}\label{sec:system}

With Lemma~\ref{lem:test} at hand, we now assemble the discrete model whose lifting is the linear system of Proposition~\ref{prop:comparison}. It has three kinds of variables, which represent the decisions, the bits of the partial sums and the images of their prefixes. For each item $j\in[n]$, a binary variable $Y_j$ indicates whether item $j$ is selected. For $j=0,\dots,n$, we represent the partial sum $W_j=\sum_{i=1}^ja_iY_i$ by binary variables $W_j[1],\dots,W_j[m]$, where $W_0[i]\defeq0$ for all $i\in[m]$. For $j\in[n]$, we link consecutive partial sums by the binary addition constraints
\begin{equation}\label{eq:addition}
 W_{j-1}[i]+a_j[i]Y_j+\Gamma_{j,i+1}=W_j[i]+2\Gamma_{j,i}
 \qquad\forall i\in[m],
\end{equation}
where $\Gamma_{j,1}\defeq0$, $\Gamma_{j,m+1}\defeq0$ and $\Gamma_{j,2},\dots,\Gamma_{j,m}$ are binary carry variables. To impose $W_n\ge D$, we represent the surplus $\tilde W\defeq W_n-D$ by binary variables $\tilde W[1],\dots,\tilde W[m]$ and add the constraints
\begin{equation}\label{eq:surplus}
 \tilde W[i]+D[i]+\tilde\Gamma_{i+1}=W_n[i]+2\tilde\Gamma_i\qquad\forall i\in[m],
\end{equation}
where $\tilde\Gamma_1\defeq0$, $\tilde\Gamma_{m+1}\defeq0$ and $\tilde\Gamma_2,\dots,\tilde\Gamma_m$ are binary carry variables.

Given a parameter $0<\eta\le1$, which we fix in Section~\ref{sec:analysis}, let $h_\sigma$, $\sigma\in\Sigma$, be the linear maps of Lemma~\ref{lem:test} for $m$ and $\eta$. For $j=0,\dots,n$ and $\ell\in[m]$, we include a copy of the discrete model of Lemma~\ref{lem:test} for the prefix $\pref{W_j}{\ell}$. We denote its image variables by $H_{j\ell}^\sigma$, $\sigma\in\Sigma$, and set $H_{j0}^\sigma\defeq0$. Since the maps are linear, we can link the images of consecutive prefixes by the constraints
\begin{equation}\label{eq:update}
 H_{j\ell}^\sigma=H_{j,\ell-1}^\sigma+W_j[\ell]\,h_\sigma(e_\ell)
 \qquad\forall \ell\in[m],\ \sigma\in\Sigma.
\end{equation}

Finally, let $\Lambda$ be the set of solutions of the level-$9$ lifting \eqref{eq:lifting} of the discrete model above. The linear system of Proposition~\ref{prop:comparison} consists of the constraints
\begin{equation}\label{eq:LP}
 \lambda\in\Lambda,\qquad y_j=\lambda_{\{Y_j\}}(1)\quad\forall j\in[n],\qquad w^\top y\ge d,\qquad y\in[0,1]^n.
\end{equation}
We use the level-$9$ lifting so that conditioning on $Y_j=\beta$ yields a solution of the level-$8$ lifting.

\section{Analysis of the formulation}\label{sec:analysis}

In this section, we prove Proposition~\ref{prop:comparison} for the formulation \eqref{eq:LP}. In Section~\ref{sec:comparisons}, we define the linear functions $A_j(t)$ and $A_{ji}^\beta(t)$ through approximate comparisons of the partial sums with thresholds. The main difficulty is to verify \eqref{eq:transition}, since a solution of the lifting does not provide a joint distribution of the bits of two consecutive partial sums. We overcome this difficulty in Section~\ref{sec:adding} by constructing such a distribution conditional on events that involve only a few variables.

\subsection{Approximate comparisons}\label{sec:comparisons}

For $t\in\set T$ and an $m$-bit integer $W$ whose prefixes $\pref W\ell$ have image variables $H_\ell^\sigma$ as in Section~\ref{sec:system}, we define
\[
 \chi_\ell^\sigma(W,t)\defeq
 \ind{H_\ell^\sigma=h_\sigma(\pref t\ell)},\qquad \ell=0,\dots,m,\ \sigma\in\Sigma.
\]
Replacing each comparison of prefixes by the comparison of their images under $h_\sigma$ and averaging over $\sigma$, we approximate $\ind{W>t}$ and $\ind{W\le t}$ by
\begin{equation}\label{eq:greater}
\begin{aligned}
 \Ggt(W,t)&\defeq\E_\sigma\sum_{\ell=1}^m \chi_{\ell-1}^\sigma(W,t)\ind{W[\ell]>t[\ell]},\\
 \Gle(W,t)&\defeq\E_\sigma\left(\sum_{\ell=1}^m \chi_{\ell-1}^\sigma(W,t)\ind{W[\ell]<t[\ell]}
                              +\chi_m^\sigma(W,t)\right),
\end{aligned}
\end{equation}
respectively. For a solution of \eqref{eq:LP}, we define
\begin{equation}\label{eq:A}
 A_j(t)\defeq\mu[\Ggt(W_j,t)],\qquad
 A_{ji}^\beta(t)\defeq\mu[\ind{Y_i=\beta}\Ggt(W_j,t)].
\end{equation}
Note that $A_j(t)$ and $A_{ji}^\beta(t)$ are linear functions of $\lambda$, since each term in \eqref{eq:A} involves at most three variables.

Unlike the indicators they approximate, $\Ggt(W,t)$ and $\Gle(W,t)$ can sum to more than one, because distinct prefixes $\pref W\ell$ and $\pref t\ell$ can have the same image under some $h_\sigma$. The following lemma bounds the excess
\[
 M(W,t)\defeq\E_\sigma\sum_{\ell=1}^m \chi_\ell^\sigma(W,t)\ind{W[\ell]\ne t[\ell]}.
\]

\begin{lemma}\label{lem:sum}
Consider a solution of the level-$k$ lifting with $k\ge8$ of a model that contains the variables and constraints of Section~\ref{sec:system} for the prefixes of $W$. Then $\mu[M(W,t)]\le m\eta$. Moreover, for every event $C$ involving at most two variables,
\begin{equation}\label{eq:partition}
 \mu[\ind C(\Ggt(W,t)+\Gle(W,t))]=\mu[C]+\mu[\ind C M(W,t)].
\end{equation}
\end{lemma}
\begin{proof}
Fix $\sigma$ and write $\chi_\ell\defeq\chi_\ell^\sigma(W,t)$. By \eqref{eq:update}, we have $\chi_\ell=\chi_{\ell-1}$ whenever $W[\ell]=t[\ell]$. Therefore,
\[
 \chi_{\ell-1}-\chi_\ell=\chi_{\ell-1}\ind{W[\ell]\ne t[\ell]}-\chi_\ell\ind{W[\ell]\ne t[\ell]}\qquad\forall\ell\in[m].
\]
Multiplying these identities by $\ind C$, taking expectations, summing over $\ell$ and using $\chi_0=1$ and $\ind{W[\ell]\ne t[\ell]}=\ind{W[\ell]>t[\ell]}+\ind{W[\ell]<t[\ell]}$, we obtain
\[
 \begin{aligned}
 &\mu\Big[\ind C\Big(\sum_{\ell=1}^m\chi_{\ell-1}\ind{W[\ell]>t[\ell]}+\sum_{\ell=1}^m\chi_{\ell-1}\ind{W[\ell]<t[\ell]}+\chi_m\Big)\Big]\\
 &\qquad=\mu[C]+\mu\Big[\ind C\sum_{\ell=1}^m\chi_\ell\ind{W[\ell]\ne t[\ell]}\Big].
 \end{aligned}
\]
Averaging over $\sigma$ yields \eqref{eq:partition}. Applying Lemma~\ref{lem:test}(b) to the copy of the model for the prefix $\pref W\ell$ with $i=\ell$ and $u=\pref t\ell$, we obtain
\[
 \E_\sigma\mu[\chi_\ell^\sigma(W,t)=1,\ W[\ell]\ne t[\ell]]\le\eta\,\mu[W[\ell]\ne t[\ell]]\le\eta
\]
for every $\ell\in[m]$. Summing over $\ell$ proves $\mu[M(W,t)]\le m\eta$.
\end{proof}

\subsection{Adding an item}\label{sec:adding}

Given $Y_j=\beta$, the partial sum $W_j$ arises from $W_{j-1}$ by adding the fixed number $\beta a_j$. Throughout this subsection, $U$ and $V$ denote two $m$-bit integers represented by binary variables and linked by the binary addition constraints
\begin{equation}\label{eq:fixedadd}
 U[i]+\alpha[i]+\Gamma_{i+1}=V[i]+2\Gamma_i\qquad\forall i\in[m],
\end{equation}
where $\alpha\in\set T$, $\Gamma_1\defeq0$, $\Gamma_{m+1}\defeq0$ and $\Gamma_2,\dots,\Gamma_m$ are binary carry variables. The following lemma provides the joint distribution that the lifting lacks.

\begin{lemma}\label{lem:path}
Consider a solution of the level-$k$ lifting with $k\ge8$ of a model that contains \eqref{eq:fixedadd}. Let $C$ be an event of positive probability involving at most four variables. Then there exists a probability distribution of $(U,V)$ such that $V=U+\alpha$ holds with probability one and each bit $U[i]$ and $V[i]$ has the same distribution as under the solution conditional on $C$.
\end{lemma}
\begin{proof}
For $i\in[m]$, consider the joint distribution of $\Gamma_{i+1}$, $U[i]$, $V[i]$ and $\Gamma_i$ conditional on $C$, which is well defined because at most eight variables are involved. Starting with $\Gamma_{m+1}=0$, for $i=m,m-1,\dots,1$, we draw $(U[i],V[i],\Gamma_i)$ from the conditional distribution given $C$ and the value of $\Gamma_{i+1}$ drawn in the previous step. By \eqref{eq:marginal}, the distributions for the bits $i$ and $i+1$ induce the same distribution of their common carry variable $\Gamma_{i+1}$. It follows by induction that each quadruple $(\Gamma_{i+1},U[i],V[i],\Gamma_i)$ has the prescribed distribution. In particular, every equation in \eqref{eq:fixedadd} holds with probability one, which implies $V=U+\alpha$.
\end{proof}

Using Lemma~\ref{lem:path}, we now relate the approximate comparisons of $U$ and $V$ with thresholds.

\begin{lemma}\label{lem:shift}
Consider a solution of the level-$k$ lifting with $k\ge8$ of a model that contains \eqref{eq:fixedadd} and the variables and constraints of Section~\ref{sec:system} for the prefixes of $V$.
\begin{enumerate}
 \item[\textup{(a)}] If the model also contains these variables and constraints for the prefixes of $U$, then, for all $t,t'\in\set T$ with $t\ge t'+\alpha$,
\begin{equation}\label{eq:shift}
 \mu[\Ggt(V,t)]\le\mu[\Ggt(U,t')]+4(m+1)^3\eta.
\end{equation}
 \item[\textup{(b)}] For all $t\in\set T$ with $t<\alpha$, we have $\mu[\Ggt(V,t)]\ge1-m(m+1)\eta$.
\end{enumerate}
\end{lemma}
\begin{proof}
(a) We write $\Ggt'\defeq\Ggt(V,t)$, $M'\defeq M(V,t)$, $\Ggt\defeq\Ggt(U,t')$ and $\Gle\defeq\Gle(U,t')$. We first show that
\begin{equation}\label{eq:GL}
 \mu[\Ggt'\Gle]\le 2m^2(m+1)\eta.
\end{equation}
The product expands into $m(m+1)$ pairs of terms, each averaged over $(\sigma,\tau)\in\Sigma\times\Sigma$. For $\ell,\ell'\in[m]$ and $\sigma,\tau\in\Sigma$, consider the event
\[
 C\defeq\{\chi_{\ell-1}^\sigma(V,t)=1,\ V[\ell]>t[\ell],\
     \chi_{\ell'-1}^\tau(U,t')=1,\ U[\ell']<t'[\ell']\},
\]
which involves four variables. Suppose that $\mu[C]>0$ and let $(U,V)$ be distributed as in Lemma~\ref{lem:path}. Then $V[\ell]>t[\ell]$ and $U[\ell']<t'[\ell']$ hold with probability one. In addition, if $V[i]=t[i]$ for all $i<\ell$ and $U[i]=t'[i]$ for all $i<\ell'$, then $V>t$ and $U<t'$, contradicting $V=U+\alpha$ and $t\ge t'+\alpha$. Thus, with probability one, $V[i]\ne t[i]$ for some $i<\ell$ or $U[i]\ne t'[i]$ for some $i<\ell'$. By the union bound and Lemma~\ref{lem:path},
\[
 \begin{aligned}
 \mu[C]&\le\sum_{i<\ell}\mu[C,\ V[i]\ne t[i]]+
               \sum_{i<\ell'}\mu[C,\ U[i]\ne t'[i]]\\
 &\le\sum_{i<\ell}\mu[\chi_{\ell-1}^\sigma(V,t)=1,\ V[i]\ne t[i]]\\
 &\quad+\sum_{i<\ell'}\mu[\chi_{\ell'-1}^\tau(U,t')=1,\ U[i]\ne t'[i]].
 \end{aligned}
\]
Averaging over $\sigma$ and $\tau$ and applying Lemma~\ref{lem:test}(b) to each term, we obtain $\E_{\sigma,\tau}\mu[C]\le 2m\eta$. The same argument applies to the pairs that involve the last term $\chi_m^\tau(U,t')$ of $\Gle$, since $V>t$ and $U=t'$ also contradict $V=U+\alpha$ and $t\ge t'+\alpha$. This proves \eqref{eq:GL}.

Applying \eqref{eq:partition} for $U$ to each term of $\Ggt'$ and then \eqref{eq:partition} for $V$ to each term of $\Ggt$, we obtain
\[
 \mu[\Ggt']\le\mu[\Ggt'\Ggt]+\mu[\Ggt'\Gle]
 \le\mu[\Ggt]+\mu[M'\Ggt]+\mu[\Ggt'\Gle].
\]
Since $\Ggt\le m$, Lemma~\ref{lem:sum} gives $\mu[M'\Ggt]\le m\mu[M']\le m^2\eta$. Together with \eqref{eq:GL}, this yields
\[
 \mu[\Ggt']\le\mu[\Ggt]+m^2\eta+2m^2(m+1)\eta\le\mu[\Ggt]+4(m+1)^3\eta.
\]

(b) Let $t<\alpha$. Consider a term $\chi_{\ell-1}^\sigma(V,t)\ind{V[\ell]<t[\ell]}$ of $\Gle(V,t)$ with $\ell\in[m]$, let $C$ be the event that it is equal to one and suppose that $\mu[C]>0$. Under the distribution of Lemma~\ref{lem:path}, we have $V=U+\alpha\ge\alpha>t$ and $V[\ell]<t[\ell]$ with probability one. Hence, with probability one, $V[i]\ne t[i]$ for some $i<\ell$. As in Part~(a), Lemma~\ref{lem:test}(b) gives $\E_\sigma\mu[C]\le m\eta$. The same holds for the term $\chi_m^\sigma(V,t)$, because $V\ne t$ with probability one. Therefore, $\mu[\Gle(V,t)]\le m(m+1)\eta$. By \eqref{eq:partition} with $\ind C=1$, we conclude that $\mu[\Ggt(V,t)]=1+\mu[M(V,t)]-\mu[\Gle(V,t)]\ge1-m(m+1)\eta$.
\end{proof}

\subsection{Proof of Proposition~\ref{prop:comparison}}\label{sec:proofprop}

We fix $\eta\defeq\delta/(4(m+1)^3)$. We first show that projecting out $\lambda$ from \eqref{eq:LP} yields a polytope $R$ that satisfies \eqref{eq:R}. The second inclusion in \eqref{eq:R} holds by the last line of \eqref{eq:LP}. For the first inclusion, let $y$ be a feasible solution of \eqref{eq:mkp}. By \eqref{eq:weights} and $a^\top\one<2^m$, we have $D\le a^\top y<2^m$. We set $Y_j\defeq y_j$ and compute the bits of the partial sums, of the surplus and of the carries by binary arithmetic, which gives an assignment that satisfies \eqref{eq:addition} and \eqref{eq:surplus}. The images $H_{j\ell}^\sigma\defeq h_\sigma(\pref{W_j}\ell)$ satisfy \eqref{eq:update} by linearity and, by Lemma~\ref{lem:test}(a), extend to assignments of the remaining variables of each copy of the model of Lemma~\ref{lem:test}. As noted in Section~\ref{sec:lifting}, the resulting assignment yields a solution of \eqref{eq:LP} with $y_j=\lambda_{\{Y_j\}}(1)$. Hence, $y\in R$. Since $R$ is convex, it follows that $\bar P\subseteq R$.

Next, we verify \eqref{eq:split}--\eqref{eq:transition}. The equation in \eqref{eq:split} follows from \eqref{eq:marginal}. Let $i\in[n]$ and $\beta\in\bits$. If $\pi_{i\beta}=\mu[Y_i=\beta]>0$, then Lemma~\ref{lem:sum} for the conditional solution given $Y_i=\beta$ gives
\[
 \begin{aligned}
 0\le\mu[\Ggt(W_j,t)]&\le\mu[\Ggt(W_j,t)+\Gle(W_j,t)]\\
 &=1+\mu[M(W_j,t)]\le1+m\eta.
 \end{aligned}
\]
Multiplying by $\pi_{i\beta}$, we obtain $0\le A_{ji}^\beta(t)\le(1+m\eta)\pi_{i\beta}\le(1+\delta)\pi_{i\beta}$. If $\pi_{i\beta}=0$, then $A_{ji}^\beta(t)=0$. This proves \eqref{eq:split}. Since $W_0=0$, every term of $\Ggt(W_0,t)$ vanishes, which implies $A_0(t)=0$. The inequality in \eqref{eq:endpoints} follows from $m(m+1)\eta\le\delta$ and Lemma~\ref{lem:shift}(b) applied to \eqref{eq:surplus}, which is of the form \eqref{eq:fixedadd} with $U=\tilde W$, $V=W_n$ and $\alpha=D$. Finally, let $j\in[n]$ and $\beta\in\bits$ with $\pi_{j\beta}>0$. Conditioning on $Y_j=\beta$ turns \eqref{eq:addition} into \eqref{eq:fixedadd} with $U=W_{j-1}$, $V=W_j$ and $\alpha=\beta a_j$. Applying Lemma~\ref{lem:shift}(a) to the conditional solution and multiplying by $\pi_{j\beta}$ yields \eqref{eq:transition}, because $4(m+1)^3\eta=\delta$. If $\pi_{j\beta}=0$, both sides of \eqref{eq:transition} vanish.

It remains to bound the size of \eqref{eq:LP}. By Lemma~\ref{lem:test}(c), the number of variables of the discrete model and the sizes of their domains are polynomial in $n$, $m$ and $1/\eta$. Since the level-$9$ lifting involves only sets of at most nine variables, the numbers of variables and constraints of \eqref{eq:LP} are polynomial in $n$, $m$ and $1/\delta$.

\section{Construction of the linear maps}\label{sec:maps}

In this section, we prove Lemma~\ref{lem:test}. The classical maps of Section~\ref{sec:prefix} evaluate a univariate polynomial whose coefficients are the bits of $U$. A discrete variable for this polynomial would have $2^m$ values. Instead, we interpolate the bits of $U$ by a polynomial $P_U$ in several variables and evaluate it along walks in a graph. Along each step of a walk, $P_U$ depends on each parameter of the step through a univariate polynomial of low degree, which can be represented by a discrete variable with polynomially many values.

\subsection{Polynomial interpolation}\label{sec:interpolation}

Let $s\ge2$ be an integer with $(s+1)^{s^2}\ge m$, let $q>s$ be a prime and set $r\defeq(2s-1)^2$ and $\rho\defeq3r/q$. We choose $s$ and $q$ in the proof of Lemma~\ref{lem:test} at the end of this section. Fix two sets $S\subset S'\subseteq\F_q$ with $|S|=s$ and $|S'|=s+1$. We consider square matrices over $\F_q$ whose rows and columns are indexed by $S\times S$. As interpolation points, we fix $m$ distinct diagonal matrices $D_1,\dots,D_m$ with diagonal entries in $S'$, which exist since $(s+1)^{s^2}\ge m$. For each $i\in[m]$, we choose a set $\set A_i$ of $s$ diagonal matrices such that, at every diagonal position, the entries of the matrices in $\set A_i$ are the $s$ elements of $S'$ that differ from the entry of $D_i$. For a matrix $X$ and a vector $u\in\F_q^m$, we define
\begin{equation}\label{eq:interpolate}
 P_u(X)\defeq\sum_{i=1}^m u[i]\prod_{\Delta\in\set A_i}
                  \frac{\det(X-\Delta)}{\det(D_i-\Delta)}.
\end{equation}
The denominators are nonzero by the choice of $\set A_i$. If $i'\ne i$, then $D_{i'}$ agrees with some $\Delta\in\set A_i$ at a diagonal position where $D_{i'}$ and $D_i$ differ, which implies $\det(D_{i'}-\Delta)=0$. Consequently, $P_u(D_i)=u[i]$ for all $i\in[m]$.

As in \citet[Lemma~4.5]{Mao26}, we use determinants in \eqref{eq:interpolate} because the determinant is affine along every rank-one direction. To reach every interpolation point from the origin in at most $s^2$ steps, we parameterize rank-one matrices by the Lagrange polynomials
\[
 \ell_a(\alpha)\defeq\prod_{a'\in S\setminus\{a\}}\frac{\alpha-a'}{a-a'},\qquad a\in S.
\]
For $\theta=(\alpha,\beta,\gamma)\in\F_q^3$, let
\begin{equation}\label{eq:move}
 \psi(\alpha,\beta)\defeq\big(\ell_a(\alpha)\ell_{a'}(\beta)\big)_{(a,a')\in S\times S},
 \qquad g(\theta)\defeq\gamma\,\psi(\alpha,\beta)\psi(\alpha,\beta)^\top.
\end{equation}
Let $\set V$ be the linear span of the matrices $g(\theta)$, $\theta\in\F_q^3$. We consider the graph on $\set V$ in which $X$ is adjacent to $X+g(\theta)$ for every $\theta\in\F_q^3$. This graph is undirected, since $-g(\alpha,\beta,\gamma)=g(\alpha,\beta,-\gamma)$. We denote by $\dist(X,Y)$ the length of a shortest path between $X$ and $Y$. Note that translations by elements of $\set V$ preserve distances.

\begin{lemma}\label{lem:graph}
The graph has at most $q^r$ vertices and satisfies $\dist(0,D_i)\le s^2$ for all $i\in[m]$. Moreover, for every $X\in\set V$ and $u\in\F_q^m$, the polynomial $(\alpha,\beta,\gamma)\mapsto P_u(X+g(\alpha,\beta,\gamma))$ has degree at most $r$ in each of the three variables.
\end{lemma}
\begin{proof}
Each entry of $\psi(\alpha,\beta)\psi(\alpha,\beta)^\top$ is a polynomial of degree at most $2s-2$ in each of $\alpha$ and $\beta$. Expanding these entries in the monomials $\alpha^{e}\beta^{e'}$ with $0\le e,e'\le2s-2$ shows that $\set V$ is contained in the span of $(2s-1)^2=r$ matrices. Hence, $|\set V|\le q^r$. For $(a,a')\in S\times S$, the vector $\psi(a,a')$ is the unit vector indexed by $(a,a')$. Consequently, $g(a,a',\gamma)$ is the diagonal matrix whose diagonal entry at $(a,a')$ is $\gamma$ and whose other entries are zero. It follows that each $D_i$ is a sum of at most $s^2$ matrices $g(\theta)$, which shows $\dist(0,D_i)\le s^2$.

For the degree bound, recall that $\det(A+\gamma vv^\top)=\det(A)+\gamma v^\top\adj(A)v$ for every square matrix $A$ and vector $v$, where $\adj(A)$ denotes the adjugate of $A$. Applying this identity with $A=X-\Delta$ and $v=\psi(\alpha,\beta)$ shows that each determinant in \eqref{eq:interpolate}, evaluated at $X+g(\theta)$, has degree at most $2s-2$ in each of $\alpha$ and $\beta$ and at most one in $\gamma$. A product of $s$ such determinants has degree at most $s(2s-2)\le r$ in $\alpha$ and $\beta$ and at most $s\le r$ in $\gamma$.
\end{proof}

\subsection{Linear maps and the discrete model}\label{sec:model}

We now evaluate the interpolating polynomial along walks in the graph. For $X\in\set V$, $t\ge0$ and $\theta_1,\dots,\theta_t\in\F_q^3$, let $\omega_t(X)\defeq(X_0,\dots,X_t)$ be the walk with $X_0\defeq X$ and $X_j\defeq X_{j-1}+g(\theta_j)$, $j\in[t]$. Let $L$ be a positive integer and let $\Sigma\defeq(\F_q^3)^L$. Since $P_u$ is linear in $u$, the walk $\omega_L(0)=(X_0,\dots,X_L)$ with steps $\sigma=(\theta_1,\ldots,\theta_L)\in\Sigma$ defines the linear map
\begin{equation}\label{eq:map}
 h_\sigma(u)\defeq\big(P_u(X_0),P_u(X_1),\ldots,P_u(X_L)\big)\in\F_q^{L+1}.
\end{equation}

Besides the bits of $U$, the discrete model of Lemma~\ref{lem:test} contains the following variables and constraints.

\emph{Values at vertices.}
For each $X\in\set V$, we introduce a variable $Z_X\in\F_q$ that represents $P_U(X)$. We link these variables to the bits of $U$ by
\begin{equation}\label{eq:anchor}
 Z_{D_i}=U[i]\qquad\forall i\in[m].
\end{equation}

\emph{Restrictions to steps.}
For each $X\in\set V$ and $\beta,\gamma\in\F_q$, we introduce a variable $f$ whose values are the univariate polynomials over $\F_q$ of degree at most $r$, together with the constraints
\begin{equation}\label{eq:poly}
 Z_{X+g(\alpha,\beta,\gamma)}=f(\alpha)\qquad\forall\alpha\in\F_q.
\end{equation}
We introduce analogous variables in which $\beta$ or $\gamma$ is the free parameter instead of $\alpha$.

\emph{Walks.}
For each walk $\omega=(X_0,\dots,X_t)$ of length $t\le4L$ in the graph, we introduce a variable $Z_\omega\in\F_q^{t+1}$ and impose
\begin{equation}\label{eq:walk}
 Z_\omega[i]=Z_{X_i}\qquad\forall i=0,\ldots,t.
\end{equation}
For each $\sigma\in\Sigma$, we let $H_\sigma\defeq Z_\omega$ for the walk $\omega$ that defines $h_\sigma$.

\subsection{Probability of equal images}\label{sec:walk}

Fix $u\in\bits^m$ and a solution of the level-$k$ lifting with $k\ge8$ of the model \eqref{eq:anchor}--\eqref{eq:walk}. For $X\in\set V$, let $B_X$ denote the event $Z_X\ne P_u(X)$. We say that an event is defined on a walk $\omega$ if it involves only the variable $Z_\omega$. We first show that a disagreement at one neighbor of a vertex propagates to most of its neighbors.

\begin{lemma}\label{lem:onestep}
Let $X\in\set V$, $\theta_0\in\F_q^3$ and $C$ be an event defined on a walk such that $C$ implies $B_{X+g(\theta_0)}$. Then
\[
 \E_\theta\mu[C,\ B_{X+g(\theta)}^c]\le\rho\,\mu[C].
\]
\end{lemma}
\begin{proof}
Write $\theta_0=(\alpha_0,\beta_0,\gamma_0)$. We first vary $\alpha$. Let $f$ be the variable in \eqref{eq:poly} for $X$, $\beta_0$ and $\gamma_0$. By \eqref{eq:poly}, the event $C$ implies $f(\alpha_0)=Z_{X+g(\theta_0)}\ne P_u(X+g(\theta_0))$. By Lemma~\ref{lem:graph}, for every value of $f$ on $C$, the difference $f(\alpha)-P_u(X+g(\alpha,\beta_0,\gamma_0))$ is a nonzero polynomial in $\alpha$ of degree at most $r$, which vanishes for at most $r$ values of $\alpha$. Since $Z_{X+g(\alpha,\beta_0,\gamma_0)}=f(\alpha)$ holds with probability one for each $\alpha$ by \eqref{eq:poly}, one has
\[
 \E_\alpha\mu[C,\ B_{X+g(\alpha,\beta_0,\gamma_0)}^c]
 =\E_\alpha\mu[C,\ f(\alpha)=P_u(X+g(\alpha,\beta_0,\gamma_0))]
 \le\frac rq\,\mu[C].
\]
Next, we fix $\alpha$ and vary $\beta$. The same argument applies to the event ${C\cap B_{X+g(\alpha,\beta_0,\gamma_0)}}$, which involves two variables. This gives
\[
 \E_\beta\mu[C,\ B_{X+g(\alpha,\beta,\gamma_0)}^c]
 \le \frac rq\,\mu[C]+\mu[C,\ B_{X+g(\alpha,\beta_0,\gamma_0)}^c].
\]
Averaging over $\alpha$ and repeating the argument for $\gamma$, we conclude that $\E_\theta\mu[C,\ B_{X+g(\theta)}^c]\le(3r/q)\mu[C]=\rho\,\mu[C]$.
\end{proof}

To bound the left-hand side of \eqref{eq:collision}, we apply Lemma~\ref{lem:onestep} repeatedly along walks. For $X\in\set V$, $t\ge0$ and an event $C$ defined on a walk, let
\[
 F_t(X,C)\defeq\E_{\theta_1,\dots,\theta_t}\mu[C,\ Z_{\omega_t(X)}=(P_u(X_0),\ldots,P_u(X_t))].
\]

\begin{lemma}\label{lem:walk}
Let $0\le t\le L$ and let $C$ be an event defined on a walk of length at most $4(L-t)$ ending at a vertex $Y$ such that $C$ implies $B_Y$. Then
\begin{equation}\label{eq:walkbound}
 F_t(X,C)\le (2\sqrt{\rho})^t\rho^{-\dist(X,Y)/2}\mu[C]\qquad\forall X\in\set V.
\end{equation}
\end{lemma}
\begin{proof}
We proceed by induction on $t$. Since $\rho<1$, the bound holds for $t=0$. If $X=Y$, then $F_t(X,C)=0$, since $C$ implies $B_X$. Now let $t\ge1$ and $X\ne Y$. Let $Y_0$ be a neighbor of $Y$ on a shortest path from $Y$ to $X$, so that $\dist(X,Y_0)=\dist(X,Y)-1$. For a fixed first step $\theta_1=\theta$, let $X'\defeq X+g(\theta)$ and $Y'\defeq Y_0+g(\theta)$. Then $\dist(X',Y')=\dist(X,Y)-1$ and $\dist(X',Y)\le\dist(X,Y)+1$. We split $C$ into $C_1\defeq C\cap B_{Y'}$ and $C_2\defeq C\cap B_{Y'}^c$. The events $C_1$ and $C_2$ are defined on the walks obtained by appending $Y_0,Y'$ and $Y_0,Y',Y_0,Y$, respectively, to the walk of $C$. Both walks have length at most $4(L-t+1)$.

The walk $\omega_t(X)$ consists of the step from $X$ to $X'$ followed by the walk $\omega_{t-1}(X')$ with steps $\theta_2,\dots,\theta_t$. By \eqref{eq:walk}, dropping the requirement $Z_{\omega_t(X)}[0]=P_u(X)$ yields
\begin{equation}\label{eq:splitwalk}
 F_t(X,C)\le\E_\theta\left[F_{t-1}(X',C_1)+F_{t-1}(X',C_2)\right].
\end{equation}
By \eqref{eq:splitwalk} and the induction hypothesis,
\[
 F_t(X,C)\le (2\sqrt{\rho})^{t-1}
 \E_\theta\Big[\rho^{-(\dist(X,Y)-1)/2}\mu[C_1]
       +\rho^{-(\dist(X,Y)+1)/2}\mu[C_2]\Big].
\]
We have $\mu[C_1]\le\mu[C]$. Moreover, since $Y$ is a neighbor of $Y_0$ and $C$ implies $B_Y$, Lemma~\ref{lem:onestep} applied at $Y_0$ gives $\E_\theta\mu[C_2]\le\rho\,\mu[C]$. Hence,
\begin{align*}
 F_t(X,C)&\le (2\sqrt{\rho})^{t-1}
 \left(\rho^{-(\dist(X,Y)-1)/2}+\rho^{1-(\dist(X,Y)+1)/2}\right)\mu[C]\\
 &=(2\sqrt{\rho})^t\rho^{-\dist(X,Y)/2}\mu[C].\qedhere
\end{align*}
\end{proof}

\begin{proof}[Proof of Lemma~\ref{lem:test}]
Let $s\ge2$ be the smallest integer with $(s+1)^{s^2}\ge m/\eta$, let $L\defeq3r$ and let $q$ be the smallest prime with $q\ge32r(s+1)$. Then $(s+1)^{s^2}\ge m$, $q>s$ and $8\rho\le1/(s+1)$. We show that the maps \eqref{eq:map} and the model \eqref{eq:anchor}--\eqref{eq:walk} have properties (a)--(c).

(a) Given $U\in\bits^m$, we set $Z_X\defeq P_U(X)$ for all $X\in\set V$, assign to each variable in \eqref{eq:poly} the corresponding restriction of $P_U$, which has degree at most $r$ by Lemma~\ref{lem:graph}, and let each $Z_\omega$ consist of the values of $P_U$ along $\omega$. This assignment satisfies \eqref{eq:anchor}--\eqref{eq:walk} and $H_\sigma=h_\sigma(U)$ for all $\sigma\in\Sigma$.

(b) Let $i\in[m]$ and let $C\defeq B_{D_i}$, viewed as an event on the walk of length zero at $D_i$. By \eqref{eq:anchor} and $P_u(D_i)=u[i]$, the event $C$ coincides with ${\{U[i]\ne u[i]\}}$. Since $\dist(0,D_i)\le s^2\le r$ by Lemma~\ref{lem:graph} and $\rho<1$, Lemma~\ref{lem:walk} yields
\[
 \begin{aligned}
 \E_\sigma\mu[H_\sigma=h_\sigma(u),\ U[i]\ne u[i]]
 &= F_L(0,C)
 \le (2\sqrt{\rho})^{3r}\rho^{-r/2}\mu[C]\\
 &=(8\rho)^r\mu[C]\le(s+1)^{-s^2}\mu[C]\le\eta\,\mu[C].
 \end{aligned}
\]

(c) Each constraint in \eqref{eq:anchor}--\eqref{eq:walk} involves two variables. By Bertrand's postulate, $q\le64r(s+1)$. If $s>2$, then $s^{(s-1)^2}<m/\eta$ by the minimality of $s$. Therefore, $r\log q=\bigO{\log(2m/\eta)}$ and every quantity of the form $q^{\mathcal O(r)}$ is polynomial in $m$ and $1/\eta$. The model has at most $q^r$ variables $Z_X$ with $q$ values each, at most $3q^{r+2}$ variables in \eqref{eq:poly} with $q^{r+1}$ values each and at most $q^r\sum_{j=0}^{4L}q^{3j}$ walk variables with at most $q^{4L+1}$ values each. Moreover, ${|\Sigma|=q^{3L}}$ and each $H_\sigma$ takes $q^{L+1}$ values. We bound the numbers of constraints similarly. Since $L=3r$, all these quantities are polynomial in $m$ and $1/\eta$.
\end{proof}

\section{Conclusion}\label{sec:conclusion}

In this paper, we study the approximation of knapsack polytopes by polytopes of small extension complexity. Although the knapsack polytope can have exponential extension complexity, we show that it admits a fully polynomial-size relaxation scheme. This result provides a polyhedral counterpart of the classical fully polynomial-time approximation scheme for the knapsack problem. Moreover, complementing the variables yields the same result for the minimum knapsack polytope. We hope that our results pave the way toward compact approximate formulations of more general 0--1 sets.

\vspace{50pt}
\noindent\textbf{Statement on the Use of Generative AI.}
The authors used large language models (GPT Astra 6.3, Claude Fable 5.2, and Gemini Neon) to assist with literature searches, \LaTeX{} editing, improvements to the exposition, and the derivation of some of the results. The authors have independently verified all results and take full responsibility for the content of this paper.

\renewcommand{\bibfont}{\small\interlinepenalty=10000\relax}

\clearpage
\appendix
\section{Construction for rational data}\label{app:rational}

In this appendix, we prove the last statement of Theorem~\ref{thm:main}.

\begin{lemma}\label{lem:rational-weights}
For rational $w$ and $d>0$, one can compute in polynomial time $a\in\Z_+^n$ and a positive integer $D$ satisfying \eqref{eq:weights} and $a^\top\one<2^m$ with $m=\bigO{n^3}$.
\end{lemma}
\begin{proof}
Following \citet{EKMR17}, we apply the algorithm of \citet{FT87} to the vector $(w,d)$ with parameter $n+2$. It computes in polynomial time an integral vector $(a,D)$ with $\bigO{n^3}$ bits per entry such that $(w,d)^\top u$ and $(a,D)^\top u$ have the same sign for every $u\in\Z^{n+1}$ with $\|u\|_1<n+2$. For the unit vectors, this gives $a\ge0$ and $D>0$. For $u=(y,-1)$ with $y\in\bits^n$, this shows that $w^\top y\ge d$ if and only if $a^\top y\ge D$. Therefore, $a$ and $D$ satisfy \eqref{eq:weights} and $a^\top\one<2^m$ with $m=\bigO{n^3}$.
\end{proof}

\begin{lemma}\label{lem:rational-maps}
For rational $\eta$, the linear maps and the discrete model of Lemma~\ref{lem:test} can be constructed in time polynomial in $m$, $1/\eta$ and the encoding size of $\eta$.
\end{lemma}
\begin{proof}
We use the construction in the proof of Lemma~\ref{lem:test}. We find the integer $s$ by testing successive integers and the prime $q$ by trial division. We then enumerate the matrices \eqref{eq:move} and compute a basis of their span $\set V$ by Gaussian elimination over $\F_q$, which allows us to enumerate the vertices of the graph and the walks of length at most $4L$. We obtain all maps \eqref{eq:map} by evaluating \eqref{eq:interpolate} at every vertex for the $m$ unit vectors. Finally, we list the univariate polynomials in \eqref{eq:poly} through their $r+1$ coefficients. As shown in the proof of Lemma~\ref{lem:test}(c), all these objects have size $q^{\mathcal O(r)}$, which is polynomial in $m$ and $1/\eta$.
\end{proof}

\begin{proof}[Proof of the last statement of Theorem~\ref{thm:main}]
If $d\le0$, we take $Q=P=[0,1]^n$. Otherwise, we compute $a$, $D$ and $m$ by Lemma~\ref{lem:rational-weights}. Let $H$, $N$, $\delta$ and $\eta$ be as in Sections~\ref{sec:main} and~\ref{sec:analysis}. We construct the linear maps and the model of Lemma~\ref{lem:test} by Lemma~\ref{lem:rational-maps}. Together with the binary representations of $a_1,\dots,a_n$ and $D$, they give the discrete model of Section~\ref{sec:system}. For each set $J$ of at most nine variables, we compute $\Omega_J$ by enumerating the assignments of $\xi_J$ and checking the constraints that involve only variables in $J$. This yields the system \eqref{eq:LP}. Finally, we obtain an extended formulation of $Q$ from \eqref{eq:LP} as in the proof of Theorem~\ref{thm:main}. By Lemmas~\ref{lem:test}(c), \ref{lem:rational-weights} and~\ref{lem:rational-maps}, every step takes time polynomial in the input size and $1/\epsilon$.
\end{proof}

\end{document}